\documentclass[10pt]{article}
\usepackage{cite}
\usepackage{mathrsfs}
\usepackage{amsfonts}
\usepackage{amsmath}
\usepackage{amsfonts,amssymb,color}
\usepackage{dsfont}
\usepackage{curves}
\usepackage{mathrsfs}
\usepackage{pifont}
\usepackage{amssymb}
\allowdisplaybreaks

\numberwithin{equation}{section}

\date{}

\def\BigRoman{\uppercase\expandafter{\romannumeral\number\count 255 }}
\def\Romannumeral{\afterassignment\BigRoman\count255=}

\begin{document}
\title{Sufficient conditions for defect-$d$ matchings in 1-binding graphs
}
\author{\small Sizhong Zhou\footnote{Corresponding author. E-mail address: zsz\_cumt@163.com (S. Zhou)}\\
\small School of Science, Jiangsu University of Science and Technology,\\
\small Zhenjiang, Jiangsu 212100, China\\
}

\maketitle
\begin{abstract}
\noindent Let $G$ be a graph with vertex set $V(G)$ and edge set $E(G)$. The size and the adjacency spectral radius of $G$ are respectively denoted by $e(G)$ and $\rho(G)$. The binding number
of $G$ is defined as $\mbox{bind}(G)=\min\{\frac{|N_G(X)|}{|X|}:\emptyset\neq X\subseteq V(G),N_G(X)\neq V(G)\}$. A graph $G$ is said to be 1-binding if $\mbox{bind}(G)\geq1$. A set $M\subseteq
E(G)$ is called a matching if any two edges of $M$ have no vertices in common. A matching is said to be a defect-$d$ matching if it covers exactly $n-d$ vertices in $G$, where $d$ is a nonnegative
integer. In particular, a defect-0 matching is a perfect matching. In this paper, we first put forward a size condition for a connected 1-binding graph to contain a defect-$d$ matching. Then we
propose an adjacency spectral radius condition for the existence of a defect-$d$ matching in a connected 1-binding graph, which generalizes Fan and Lin's previous result [Electron. J. Combin. 31(1)
(2024) \#P1.30]. Furthermore, we characterize all extremal graphs.\\

\begin{flushleft}

(2020) Mathematics Subject Classification: 05C50, 05C70
\end{flushleft}
\end{abstract}

\section{Introduction}

The graphs discussed in this article are finite, undirected, loopless and have no multiple edges. Let $G$ be a graph with vertex set $V(G)$ and edge set $E(G)$. For a graph $G$, $o(G)$, $\delta(G)$
and $d_G(v_i)$ denote the number of odd components, the minimum degree and the degree of a vertex $v_i$ in $G$, respectively. The order and size of $G$ are denoted by $n$ and $e(G)$, respectively.
For a subset $S\subseteq V(G)$, we use $G[S]$ to denote the subgraph of $G$ induced by $S$ and write $G-S$ for $G[V(G)\setminus S]$. Let $K_n$ denote the complete graph of order $n$. For two disjoint
graphs $G_1$ and $G_2$, the union and the join of $G_1$ and $G_2$ are respectively denoted by $G_1\cup G_2$ and $G_1\vee G_2$.

The concept of the binding number was introduced by Woodall \cite{Wt}. For a subset $X\subseteq V(G)$, we denote by $N_G(X)$ the set of neighbors of $X$ in $G$. The binding number of $G$, denoted by
$\mbox{bind}(G)$, is defined as $\min\Big\{\frac{|N_G(X)|}{|X|}:\emptyset\neq X\subseteq V(G),N_G(X)\neq V(G)\Big\}$. That is,
$$
\mbox{bind}(G)=\min\Big\{\frac{|N_G(X)|}{|X|}:\emptyset\neq X\subseteq V(G),N_G(X)\neq V(G)\Big\}.
$$
A graph $G$ is said to be 1-binding if $\mbox{bind}(G)\geq1$.

A set $M\subseteq E(G)$ is called a matching if any two edges of $M$ have no vertices in common. A perfect matching (or 1-factor) in $G$ is a set of nonadjacent edges covering each vertex of $G$. A
matching is said to be a defect-$d$ matching if it covers exactly $n-d$ vertices in $G$, where $d$ is a nonnegative integer. Obviously, a defect-0 matching is a perfect matching.

Given a connected graph $G$ with $V(G)=\{v_1,v_2,\ldots,v_n\}$, the adjacency matrix of $G$ is defined by $A(G)=(a_{ij})_{n\times n}$, where $a_{ij}=1$ if $v_iv_j\in E(G)$ and $a_{ij}=0$ otherwise.
The largest eigenvalue of $A(G)$, denoted by $\rho(G)$, is called the adjacency spectral radius of $G$. We refer the reader to \cite{FS,DM,Wc,Wu,Zs,Zs1,Za,ZLB}
for the properties of the adjacency spectral radius of graphs.

A characterization for a graph with a defect-$d$ matching was provided by Berge \cite{Bs}. Little, Grant and Holton \cite{LGH} obtained some results on the existence of defect-$d$ matchings in graphs.
Farrell \cite{Fd} showed some results on defect-$d$ matchings in graphs with cyclomatic numbers 0, 1 and 2. Tutte \cite{Tt} proposed a necessary and sufficient condition for the existence of perfect
matchings in graphs. Anderson \cite{Ap} created an important threshold for a graph to possess a perfect matching by using binding number. Enomoto \cite{Et} gave a sufficient condition for a graph to
contain a perfect matching. Ota and Sueiro \cite{OS}, Ota, Plummer and Saito \cite{OPS} provided some results for graphs to have perfect matchings. O \cite{O} established a lower bound on the adjacency
spectral radius of a graph to guarantee that this graph has a perfect matching. Fan and Lin \cite{FL} claimed that a connected 1-binding graph $G$ with $n$ vertices possesses a perfect matching if
$\rho(G)>\rho(K_1\vee(K_{n-5}\cup K_3\cup K_1))$, where $n\geq12$ is an even integer. Zhou and Liu \cite{ZLp} arose a sufficient condition with respect to the $A_{\alpha}$-spectral radius for the existence
of a perfect matching in a 1-binding graph. Zhang and Lin \cite{ZL} put forward a distance spectral radius condition for the existence of a perfect matching in a graph or a bipartite graph. Fan, Goryainov,
Huang and Lin \cite{FGHL} determined a sufficient condition for the existence of a perfect matching in a bipartite graph with fixed order and minimum degree according to the adjacency spectral radius
and the signless Laplacian spectral radius, respectively.

Motivated by \cite{Bs,FL} directly, it is natural and interesting to provide some sufficient conditions for 1-binding graphs to have defect-$d$ matchings in terms of the size and the adjacency spectral
radius.

\medskip

\noindent{\textbf{Theorem 1.1.}} Let $G$ be a connected 1-binding graph of order $n\geq15d+15$, where $d$ and $n$ are two integers with $d\geq0$ and $n\equiv d$ (mod 2). If
$$
e(G)\geq e(K_1\vee(K_{n-3d-5}\cup(d+1)K_3\cup K_1)),
$$
then $G$ has a defect-$d$ matching, unless $G=K_1\vee(K_{n-3d-5}\cup(d+1)K_3\cup K_1)$.

\medskip

\noindent{\textbf{Theorem 1.2.}} Let $G$ be a connected 1-binding graph of order $n\geq15d+20$, where $d$ and $n$ are two integers with $d\geq0$ and $n\equiv d$ (mod 2). If
$$
\rho(G)\geq\rho(K_1\vee(K_{n-3d-5}\cup(d+1)K_3\cup K_1)),
$$
then $G$ has a defect-$d$ matching, unless $G=K_1\vee(K_{n-3d-5}\cup(d+1)K_3\cup K_1)$.

\medskip

We immediately obtain the following corollaries by setting $d=0$ in Theorems 1.1 and 1.2.

\medskip

\noindent{\textbf{Corollary 1.3.}} Let $G$ be a connected 1-binding graph of even order $n\geq16$. If
$$
e(G)\geq e(K_1\vee(K_{n-5}\cup K_3\cup K_1)),
$$
then $G$ has a perfect matching, unless $G=K_1\vee(K_{n-5}\cup K_3\cup K_1)$.

\medskip

\noindent{\textbf{Corollary 1.4}} (Fan and Lin \cite{FL}). Let $G$ be a connected 1-binding graph of even order $n\geq20$. If
$$
\rho(G)\geq\rho(K_1\vee(K_{n-5}\cup K_3\cup K_1)),
$$
then $G$ has a perfect matching, unless $G=K_1\vee(K_{n-5}\cup K_3\cup K_1)$.

\medskip

\section{Preliminary lemmas}

Berge \cite{Bs} proposed a characterization for a graph with a defect-$d$ matching.

\medskip

\noindent{\textbf{Lemma 2.1}} (Berge \cite{Bs}). Let $G$ be a graph of order $n$ and let $d$ be a nonnegative integer with $d\leq n$ and $n\equiv d$ (mod 2). Then $G$ contains a defect-$d$ matching if and only
if
$$
o(G-S)\leq|S|+d
$$
for all $S\subseteq V(G)$.

\medskip

\noindent{\textbf{Lemma 2.2.}} Let $n=s+\sum\limits_{i=1}^{q}n_i$. If $n_i\geq n_j$, then
$$
e(K_s\vee(K_{n_1}\cup\cdots\cup K_{n_i}\cup\cdots\cup K_{n_j}\cup\cdots\cup K_{n_q}))<e(K_s\vee(K_{n_1}\cup\cdots\cup K_{n_i+1}\cup\cdots\cup K_{n_j-1}\cup\cdots\cup K_{n_q})).
$$

\medskip

\noindent{\it Proof.} Let $G=K_s\vee(K_{n_1}\cup\cdots\cup K_{n_i}\cup\cdots\cup K_{n_j}\cup\cdots\cup K_{n_q})$ and $G'=K_s\vee(K_{n_1}\cup\cdots\cup K_{n_i+1}\cup\cdots\cup K_{n_j-1}\cup\cdots\cup K_{n_q})$.
We partition $V(G)$ as $V(G)=V(K_s)\cup V(K_{n_1})\cup\cdots\cup V(K_{n_i})\cup\cdots\cup V(K_{n_j})\cup\cdots\cup V(K_{n_q})$, where $V(K_s)=\{v_1,v_2,\ldots,v_s\}$ and $V(K_{n_i})=\{u_{i1},u_{i2},\ldots,u_{in_i}\}$
for $i=1,2,\ldots,q$. We choose $u_0\in V(K_{n_j})$. Without loss of generality, we let $u_0=u_{jn_j}$. Write $E_1=\{u_0u_{ij}:1\leq j\leq n_i\}$ and $E_2=\{u_0u_{jr}:1\leq r\leq n_j-1\}$. Then $G'=G+E_1-E_2$.
Thus, we obtain $e(G')-e(G)=n_i-(n_j-1)=n_i-n_j+1>0$ due to $n_i\geq n_j$. This yields that 
$$
e(K_s\vee(K_{n_1}\cup\cdots\cup K_{n_i}\cup\cdots\cup K_{n_j}\cup\cdots\cup K_{n_q}))<e(K_s\vee(K_{n_1}\cup\cdots\cup K_{n_i+1}\cup\cdots\cup K_{n_j-1}\cup\cdots\cup K_{n_q})).
$$
Lemma 2.2 is proved. \hfill $\Box$

\medskip

\noindent{\textbf{Lemma 2.3}} (Brouwer and Haemers \cite{BH}). Let $H$ be a subgraph of a connected graph $G$. Then
$$
\rho(G)\geq\rho(H),
$$
with equality occurring if and only if $G=H$.

\medskip

\noindent{\textbf{Lemma 2.4}} (Wu, Wang and Kang \cite{WWK}). Let $n=s+\sum\limits_{i=1}^{q}n_i$. If $n_i\geq n_j$, then
$$
\rho(K_s\vee(K_{n_1}\cup\cdots\cup K_{n_i}\cup\cdots\cup K_{n_j}\cup\cdots\cup K_{n_q}))<\rho(K_s\vee(K_{n_1}\cup\cdots\cup K_{n_i+1}\cup\cdots\cup K_{n_j-1}\cup\cdots\cup K_{n_q})).
$$

\medskip

\noindent{\textbf{Lemma 2.5}} (Hong \cite{H}). Let $G$ be a graph with $n$ vertices and $e(G)$ edges. Then
$$
\rho(G)\leq\sqrt{2e(G)-n+1},
$$
with equality if and only if $G$ is a star or a complete graph.

\medskip

\noindent{\textbf{Lemma 2.6.}} The graph $K_1\vee(K_{n-3d-5}\cup(d+1)K_3\cup K_1)$ with $n\geq3d+8$ and $n\equiv d$ (mod 2) contains no defect-$d$ matching.

\medskip

\noindent{\it Proof.} We assume $S=V(K_1)$, where $K_1$ is the first $K_1$ of the graph $K_1\vee(K_{n-3d-5}\cup(d+1)K_3\cup K_1)$. Then $|S|=1$ and $K_1\vee(K_{n-3d-5}\cup(d+1)K_3\cup K_1)-S=K_{n-3d-5}\cup(d+1)K_3\cup K_1$.
Consequently, we obtain
$$
o(K_1\vee(K_{n-3d-5}\cup(d+1)K_3\cup K_1)-S)=d+3=|S|+d+2>|S|+d.
$$
Utilizing Lemma 2.1, the graph $K_1\vee(K_{n-3d-5}\cup(d+1)K_3\cup K_1)$ with $n\geq3d+8$ and $n\equiv d$ (mod 2) contains no defect-$d$ matching. Lemma 2.6 is proved. \hfill $\Box$

\medskip

\section{The proof of Theorem 1.1}

\noindent{\it Proof of Theorem 1.1.} Suppose, to the contrary, that $G$ contains no defect-$d$ matching. By virtue of Lemma 2.1, we possess $o(G-S)\geq|S|+d+1$ for some nonempty subset $S$ of $V(G)$. Notice
that $n\equiv d$ (mod 2). Then $o(G-S)\geq|S|+d+2$. Let $|S|=s$ and $o(G-S)=q$. Then $q\geq s+d+2$. We denote by $O_1,O_2,\ldots,O_q$ the $q$ odd components of $G-S$, and set $|O_i|=n_i$ for $i=1,2,\ldots,q$.
Without loss of generality, we assume $n_q\geq\cdots\geq n_2\geq n_1$.

\medskip

\noindent{\bf Claim 1.} $n_{s+1}\geq3$.

\noindent{\it Proof.} If $n_{s+1}=1$, then it follows from $n_{s+1}\geq n_s\geq\cdots\geq n_1\geq1$ that $n_{s+1}=n_s=\cdots=n_1=1$. Write $X=V(O_1\cup O_2\cup\cdots\cup O_{s+1})$. Then $|X|=s+1$ and
$N_G(X)\subseteq S$. Combining these with $G$ being 1-binding, we conclude
$$
1\leq\mbox{bind}(G)\leq\frac{|N_G(X)|}{|X|}\leq\frac{|S|}{|X|}=\frac{s}{s+1}<1,
$$
which is impossible. Therefore, we infer $n_{s+1}\geq3$. Claim 1 is proved. \hfill $\Box$

\medskip

In terms of Claim 1, we deduce $n_i\geq3$ for $s+1\leq i\leq q$ and $n_j\geq1$ for $1\leq j\leq s$. Then $G$ is a spanning subgraph of $G_1=K_s\vee(K_{n_{s+d+2}'}\cup K_{n_{s+d+1}}\cup\cdots\cup K_{n_{s+1}}\cup K_{n_s}\cup\cdots\cup K_{n_1})$
for some positive odd integers $n_{s+d+2}'\geq n_{s+d+1}\geq\cdots\geq n_{s+1}\geq n_s\geq\cdots\geq n_1$ satisfying $n_{s+1}\geq3$ and $\sum\limits_{i=1}^{s+d+1}n_i+n_{s+d+2}'=n-s$. Thus, we have
\begin{align}\label{eq:3.1}
e(G)\leq e(G_1),
\end{align}
with equality if and only if $G=G_1$. Write $G_2=K_s\vee(K_{n-2s-3d-3}\cup(d+1)K_3\cup sK_1)$, where $n\geq2s+3d+6$. Using Lemma 2.2, we have
\begin{align}\label{eq:3.2}
e(G_1)\leq e(G_2),
\end{align}
with equality if and only if $(n_1,\ldots,n_s,n_{s+1},\ldots,n_{s+d+1},n_{s+d+2}')=(\underbrace{1,\ldots,1}\limits_{s},\underbrace{3,\ldots,3}\limits_{d+1},n-2s-3d-3)$. Notice that $s\geq1$. We shall divide the
proof into the following two cases in view of the value of $s$.

\noindent{\bf Case 1.} $s=1$.

Then $G_2=K_1\vee(K_{n-3d-5}\cup(d+1)K_3\cup K_1)$. Using \eqref{eq:3.1} and \eqref{eq:3.2}, we get
$$
e(G)\leq e(K_1\vee(K_{n-3d-5}\cup(d+1)K_3\cup K_1)),
$$
where the equality occurs if and only if $G=K_1\vee(K_{n-3d-5}\cup(d+1)K_3\cup K_1)$. By Lemma 2.6, $K_1\vee(K_{n-3d-5}\cup(d+1)K_3\cup K_1)$ admits no defect-$d$ matching. Consequently, we obtain a contradiction.

\noindent{\bf Case 2.} $s\geq2$.

Let $G_*=K_1\vee(K_{n-3d-5}\cup(d+1)K_3\cup K_1)$. Recall that $G_2=K_s\vee(K_{n-2s-3d-3}\cup(d+1)K_3\cup sK_1)$ and $n\geq2s+3d+6$. By a direct calculation, we deduce
\begin{align*}
e(G_2)-e(G_*)=&\binom{n-s-3d-3}{2}+3(d+1)s+s^{2}+3(d+1)\\
&-\binom{n-3d-4}{2}-3(d+1)-1-3(d+1)\\
=&\frac{1}{4}(s-1)(-4n+6s+24d+32)\\
\leq&\frac{1}{4}(s-1)(-n-3(2s+3d+6)+6s+24d+32)\\
& \ \ \ \ \ \ (\mbox{since} \ s\geq2 \ \mbox{and} \ n\geq2s+3d+6)\\
=&\frac{1}{4}(s-1)(-n+15d+14)\\
<&0 \ \ \ \ \ \ (\mbox{since} \ s\geq2 \ \mbox{and} \ n\geq15d+15),
\end{align*}
which leads to $e(G_2)<e(G_*)$. Together with \eqref{eq:3.1} and \eqref{eq:3.2}, we obtain
$$
e(G)\leq e(G_1)\leq e(G_2)<e(G_*)=e(K_1\vee(K_{n-3d-5}\cup(d+1)K_3\cup K_1)),
$$
which contradicts $e(G)\geq e(K_1\vee(K_{n-3d-5}\cup(d+1)K_3\cup K_1))$. Theorem 1.1 is proved. \hfill $\Box$

\medskip

\section{The proof of Theorem 1.2}

\noindent{\it Proof of Theorem 1.2.} Suppose, to the contrary, that $G$ has no defect-$d$ matching. Applying Lemma 2.1, we conclude $o(G-S)\geq|S|+d+1$ for some nonempty subset $S$ of $V(G)$. Since $n\equiv d$
(mod 2), we possess $o(G-S)\geq|S|+d+2$. Let $|S|=s$ and $o(G-S)=q$. Then $q\geq s+d+2$. The $q$ odd components of $G-S$ are denoted by $O_1,O_2,\ldots,O_q$, where $|O_i|=n_i$ for $i=1,2,\ldots,q$. Without loss
of generality, we assume $n_q\geq\cdots\geq n_2\geq n_1$.

From Claim 1, we conclude $n_i\geq3$ for $s+1\leq i\leq q$ and $n_j\geq1$ for $1\leq j\leq s$. Then $G$ is a spanning subgraph of $G_1=K_s\vee(K_{n_{s+d+2}'}\cup K_{n_{s+d+1}}\cup\cdots\cup K_{n_{s+1}}\cup K_{n_s}\cup\cdots\cup K_{n_1})$
for some positive odd integers $n_{s+d+2}'\geq n_{s+d+1}\geq\cdots\geq n_{s+1}\geq n_s\geq\cdots\geq n_1$ satisfying $n_{s+1}\geq3$ and $\sum\limits_{i=1}^{s+d+1}n_i+n_{s+d+2}'=n-s$. In light of Lemma 2.3, we
admit
\begin{align}\label{eq:4.1}
\rho(G)\leq\rho(G_1),
\end{align}
with equality if and only if $G=G_1$. Write $G_2=K_s\vee(K_{n-2s-3d-3}\cup(d+1)K_3\cup sK_1)$, where $n\geq2s+3d+6$. By Lemma 2.4, we conclude
\begin{align}\label{eq:4.2}
\rho(G_1)\leq\rho(G_2),
\end{align}
with equality if and only if $(n_1,\ldots,n_s,n_{s+1},\ldots,n_{s+d+1},n_{s+d+2}')=(\underbrace{1,\ldots,1}\limits_{s},\underbrace{3,\ldots,3}\limits_{d+1},n-2s-3d-3)$. Notice that $s\geq1$. The following proof
will be divided into two cases in light of the value of $s$.

\noindent{\bf Case 1.} $s=1$.

Then $G_2=K_1\vee(K_{n-3d-5}\cup(d+1)K_3\cup K_1)$. By \eqref{eq:4.1} and \eqref{eq:4.2}, we infer
$$
\rho(G)\leq\rho(K_1\vee(K_{n-3d-5}\cup(d+1)K_3\cup K_1)),
$$
where the equality follows if and only if $G=K_1\vee(K_{n-3d-5}\cup(d+1)K_3\cup K_1)$. By Lemma 2.6, $K_1\vee(K_{n-3d-5}\cup(d+1)K_3\cup K_1)$ has no defect-$d$ matching. Hence, we obtain a contradiction.

\noindent{\bf Case 2.} $s\geq2$.

Let $G_*=K_1\vee(K_{n-3d-5}\cup(d+1)K_3\cup K_1)$. Since $G_*$ contains $K_{n-3d-4}$ as a proper subgraph, it follows from Lemma 2.3 that
\begin{align}\label{eq:4.3}
\rho(G_*)>\rho(K_{n-3d-4})=n-3d-5.
\end{align}

Recall that $G_2=K_s\vee(K_{n-2s-3d-3}\cup(d+1)K_3\cup sK_1)$. By a simple computation, we get
\begin{align}\label{eq:4.4}
2e(G_2)=&2\binom{n-s-3d-3}{2}+6s(d+1)+2s^{2}+6(d+1)\nonumber\\
=&n^{2}-(2s+6d+7)n+3s^{2}+(12d+13)s+9d^{2}+27d+18.
\end{align}
Utilizing \eqref{eq:4.4} and Lemma 2.5, we conclude
\begin{align}\label{eq:4.5}
\rho(G_2)\leq&\sqrt{2e(G_2)-n+1}\nonumber\\
=&\sqrt{n^{2}-(2s+6d+8)n+3s^{2}+(12d+13)s+9d^{2}+27d+19}\nonumber\\
=&\sqrt{3s^{2}+(12d+13-2n)s+n^{2}-(6d+8)n+9d^{2}+27d+19}.
\end{align}
Write $\varphi(s)=3s^{2}+(12d+13-2n)s+n^{2}-(6d+8)n+9d^{2}+27d+19$. Notice that $s\geq2$ and $n\geq2s+3d+6$. Consequently, $2\leq s\leq\frac{n-3d-6}{2}$. In light of $n\geq15d+20$, we admit
\begin{align*}
\varphi(2)-\varphi\Big(\frac{n-3d-6}{2}\Big)=&12+2(12d+13-2n)-3\Big(\frac{n-3d-6}{2}\Big)^{2}-(12d+13-2n)\Big(\frac{n-3d-6}{2}\Big)\\
=&\frac{1}{4}(n-3d-10)(n-15d-20)\\
\geq&0.
\end{align*}
This yields that $\varphi(\frac{n-3d-6}{2})\leq\varphi(2)$. Hence, we deduce
\begin{align}\label{eq:4.6}
\varphi(s)\leq\max\Big\{\varphi(2),\varphi\Big(\frac{n-3d-6}{2}\Big)\Big\}\leq\varphi(2)
\end{align}
for $2\leq s\leq\frac{n-3d-6}{2}$. By virtue of \eqref{eq:4.5}, \eqref{eq:4.6}, $d\geq0$ and $n\geq15d+20$, we obtain
\begin{align}\label{eq:4.7}
\rho(G_2)\leq&\sqrt{\varphi(s)}\nonumber\\
\leq&\sqrt{\varphi(2)}\nonumber\\
=&\sqrt{12+2(12d+13-2n)+n^{2}-(6d+8)n+9d^{2}+27d+19}\nonumber\\
=&\sqrt{(n-3d-5)^{2}-2n+21d+32}\nonumber\\
\leq&\sqrt{(n-3d-5)^{2}-2(15d+20)+21d+32}\nonumber\\
=&\sqrt{(n-3d-5)^{2}-9d-8}\nonumber\\
<&n-3d-5.
\end{align}
According to \eqref{eq:4.3} and \eqref{eq:4.7}, we conclude
$$
\rho(G_2)<n-3d-5<\rho(G_*)=\rho(K_1\vee(K_{n-3d-5}\cup(d+1)K_3\cup K_1)).
$$
Combining this with \eqref{eq:4.1} and \eqref{eq:4.2}, we have
$$
\rho(G)\leq\rho(G_1)\leq\rho(G_2)<\rho(K_1\vee(K_{n-3d-5}\cup(d+1)K_3\cup K_1)),
$$
which contradicts $\rho(G)\geq\rho(K_1\vee(K_{n-3d-5}\cup(d+1)K_3\cup K_1))$. Theorem 1.2 is proved. \hfill $\Box$

\section*{Declaration of competing interest}

The authors declare that they have no known competing financial interests or personal relationships that could have appeared to influence the work reported in this paper.

\section*{Data availability}

No data was used for the research described in the article.

\section*{AI Contribution}

No use of AI tools were made in the preparation of this article.




\begin{thebibliography}{9999}

\bibitem {Wt} D. Woodall, The binding number of a graph and its Anderson number, J. Combin. Theory Ser. B 15(3) (1973) 225--255.

\bibitem {FS} S. Filipovski, D. Stevanovi\'c,  A note on the bounds for the spectral radius of graphs, Linear Algebra Appl. 667 (2023) 1--9.

\bibitem {DM} J. Das, S. Mohanty,  Maximization of the spectral radius of block graphs with agiven dissociation number, Appl. Math. Comput. 465 (2024) 128424.

\bibitem {Wc} J. Wu, Characterizing spanning trees via the size or the spectral radius of graphs, Aequationes Math. 98(6) (2024) 1441--1455.

\bibitem {Wu} J. Wu, Sufficient conditions for a graph with minimum degree to have a component factor, Proc. Rom. Acad. Ser. A Math. Phys. Tech. Sci. Inf. Sci. 27(1) (2026) 3--10.

\bibitem {Zs} S. Zhou, Some spectral conditions for star-factors in bipartite graphs, Discrete Appl. Math. 369 (2025) 124--130.

\bibitem {Zs1} S. Zhou, Sufficient conditions for a graph with minimum degree to be $k$-critical with respect to an odd $[1,b]$-factor, Discrete Math. 349(11) (2026) 115251.

\bibitem {Za} S. Zhou, A result on spanning trees with bounded total excess, Discrete Appl. Math. 388 (2026) 130--135.

\bibitem {ZLB} S. Zhou, H. Liu, Q. Bian, $A_{\alpha}$-spectral radius and path-factor covered graphs, AIMS Math. 11(9) (2026) 28646--28664.

\bibitem {Bs} C. Berge, Sur le couplage maximum d'un graphe, C.R. Acad. Sci. Paris 247 (1958) 258--259.

\bibitem {LGH} C. Little, D. Grant, D. Holton, On defect-$d$ matchings in graphs, Discrete Math. 13 (1975) 41--54.

\bibitem {Fd} E. Farrell, Defect-$d$ matchings in graphs with cyclomatic numbers 0, 1 and 2, Discrete Math. 33 (1981) 259--266.

\bibitem {Tt} W. Tutte, The factorization of linear graphs, J. London Math. Soc. 22 (1947) 107--111.

\bibitem {Ap} J. Anderson. Perfect matchings in a graph. J. Combin. Theory Ser B. 10 (1971) 183--186.

\bibitem {Et} H. Enomoto, Toughness and the existence of k-factors. III, Discrete Math. 189 (1998) 277--282.

\bibitem {OS} K. Ota, G. Sueiro, Forbidden induced subgraphs for perfect matchings, Graphs Combin 29 (2013) 289--299.

\bibitem {OPS} K. Ota, M. Plummer, A. Saito, Forbidden triples for perfect matchings, J. Graph Theory 67 (2011) 250--259.

\bibitem {O} S. O, Spectral radius and matchings in graphs, Linear Algebra Appl. 614 (2021) 316--324.

\bibitem {FL} D. Fan, H. Lin, Binding number, $k$-factor and spectral radius of graphs, Electron. J. Combin. 31(1) (2024) \#P1.30.

\bibitem {ZLp} S. Zhou, H. Liu, Perfect matchings and $A_{\alpha}$-spectral radius in 1-binding graphs, Discrete Appl. Math. 397 (2027) 35--42.

\bibitem {ZL} Y. Zhang, H. Lin, Perfect matching and distance spectral radius in graphs and bipartite graphs, Discrete Appl. Math. 304 (2021) 315--322.

\bibitem {FGHL} D. Fan, S. Goryainov, X. Huang, H. Lin, The spanning $k$-trees, perfect matchings and spectral radius of graphs, Linear Multilinear Algebra 70 (2022) 7264--7275.

\bibitem {BH} A. Brouwer, W. Haemers, Spectra of Graphs—Monograph. Springer, Berlin (2011)

\bibitem {WWK} J. Wu, J. Wang, L. Kang, Spectral conditions for matching extension, Appl. Math. Comput. 483 (2024) 128982.

\bibitem {H} Y. Hong, A bound on the spectral radius of graphs, Linear Algebra Appl. 108 (1988) 135--139.



\end{thebibliography}
\end{document}